\documentclass[10pt,a4paper,reqno]{amsart}
\usepackage[T1]{fontenc}
\usepackage[margin=28mm,top=25mm,bottom=25mm,headheight=15pt,headsep=8mm]{geometry}
\usepackage{amsmath,amssymb,amsthm}
\usepackage{newtxtext,newtxmath,microtype}
\usepackage{xcolor,enumitem,needspace}
\usepackage{dynkin-diagrams}
\definecolor{link}{RGB}{22,64,92}
\usepackage[unicode,colorlinks,linkcolor=link,citecolor=link,urlcolor=link,
  hypertexnames=false,bookmarksnumbered,
  pdftitle={The Gelfand-Kirillov problem for reductive Lie algebras},
  pdfsubject={Weyl and Poisson presentations over the centre},
  pdfkeywords={Gelfand-Kirillov conjecture, reductive Lie algebras,
    Weyl division rings, Poisson fields, canonical pairs}]{hyperref}
\usepackage{bookmark}
\bookmarksetup{open,openlevel=1}

\newtheorem{theorem}{Theorem}
\newtheorem{proposition}[theorem]{Proposition}
\newtheorem{corollary}[theorem]{Corollary}
\numberwithin{equation}{section}
\newcommand{\g}{\mathfrak g}
\newcommand{\s}{\mathfrak s}
\newcommand{\h}{\mathfrak h}

\newcommand{\fr}{\mathfrak r}
\newcommand{\slie}{\mathfrak{sl}}
\newcommand{\liez}{\mathfrak z}
\newcommand{\HH}{\mathcal H}
\newcommand{\bkt}[2]{[#1,#2]_{\ast}}
\DeclareMathOperator{\Frac}{Frac}
\DeclareMathOperator{\Sym}{Sym}
\DeclareMathOperator{\gr}{gr}
\DeclareMathOperator{\trdeg}{trdeg}
\DeclareMathOperator{\rk}{rk}
\DeclareMathOperator{\ad}{ad}
\DeclareMathOperator{\pr}{pr}
\DeclareMathOperator{\sym}{sym}
\setlist[enumerate]{leftmargin=2.45em,label=\textup{(\roman*)},itemsep=1pt,topsep=4pt}
\title[The Gelfand--Kirillov problem for reductive Lie algebras]
{The Gelfand--Kirillov problem\\for reductive Lie algebras}

\newcommand{\ManuscriptAuthor}{Boris Gavrish}
\author[]{\ManuscriptAuthor}
\address[\ManuscriptAuthor]{HSE University, Moscow, Russia}
\email{gavrish.boris@list.ru}
\hypersetup{pdfauthor={\ManuscriptAuthor}}
\date{}

\begin{document}

\begin{abstract}
Let \(\g\) be a finite-dimensional reductive Lie algebra over an
algebraically closed field of characteristic zero. We prove that the
fraction division ring of \(U(\g)\) is a Weyl division ring over its
centre if and only if every simple factor of \([\g,\g]\) has type
\(A\). The same criterion holds for rational canonical coordinates
on \(\g^*\). Both assertions persist under extension of scalars and
adjunction of free canonical pairs.
\end{abstract}
\maketitle
\setlength{\abovedisplayskip}{7pt plus 2pt minus 1pt}
\setlength{\belowdisplayskip}{7pt plus 2pt minus 1pt}
\setlength{\abovedisplayshortskip}{4pt}
\setlength{\belowdisplayshortskip}{5pt}

\section{Introduction}\label{sec:intro}

Let \(\g\) be a finite-dimensional reductive Lie algebra over an
algebraically closed field \(k\) of characteristic zero. Write
\[
 \g=\liez\oplus\g_1\oplus\cdots\oplus\g_s,\qquad
 [\g,\g]=\g_1\oplus\cdots\oplus\g_s ,
\]
where \(\liez\) is the centre and the \(\g_i\) are simple ideals.
The rank \(\ell\) of \(\g\) is \(\dim\liez\) plus the sum of the ranks of the simple ideals.

For a field extension \(F/k\), put \(\g_F=F\otimes_k\g\). We consider
\[
 D(\g_F)=\Frac U(\g_F),\qquad
 S(\g_F)=\Frac\Sym(\g_F)=F(\g_F^*).
\]
Here \(\Frac\) inverts all nonzero elements. In the enveloping
algebra the generators \(a,b\in\g_F\) satisfy \(ab-ba=[a,b]\).
In the symmetric algebra they are the linear functions
\(a(\lambda)=\lambda(a)\) on the dual space. They satisfy \(ab=ba\),
and the rule \(\{a,b\}=[a,b]\) extends by the product and quotient
rules to the Lie--Poisson bracket on rational functions.

Write \(\bkt{a}{b}\) for the commutator in \(D\) or the Poisson
bracket in \(S\). Both brackets are skew-symmetric, satisfy the
Jacobi identity and obey
\[
 \bkt{a}{bc}=\bkt{a}{b}c+b\bkt{a}{c},\qquad
 \bkt{a}{b^{-1}}=-b^{-1}\bkt{a}{b}b^{-1}.
\]
The second formula follows by bracketing \(bb^{-1}=1\) with \(a\).
In either case the \emph{centre} consists of the elements whose
bracket with every element is zero. We use \emph{commute} in this
bracket sense throughout.

A \emph{canonical presentation} consists of positions
\(q=(q_1,\ldots,q_r)\) and momenta \(p=(p_1,\ldots,p_r)\) satisfying
\begin{equation}\label{eq:pairs}
 \bkt{p_i}{q_j}=\delta_{ij},\qquad
 \bkt{q_i}{q_j}=\bkt{p_i}{p_j}=0
\end{equation}
and generating the division ring or field over its full centre. We allow \(r=0\) for the commutative case.

The Weyl algebra \(A_m(F)\) is generated by \(m\) pairs \(q',p'\)
subject only to the commutator relations \eqref{eq:pairs}. Its
Poisson counterpart is the polynomial algebra \(F[q',p']\) with
the same bracket relations. We adjoin these pairs freely, making
them commute with \(\g_F\), and put
\[
 D_m(\g_F)=\Frac\big(U(\g_F)\otimes_F A_m(F)\big),\qquad
 S_m(\g_F)=\Frac\big(\Sym(\g_F)[q',p']\big).
\]
At \(m=0\) these are \(D(\g_F)\) and \(S(\g_F)\).

\pdfbookmark[2]{Theorem 1. The classification}{mainclassification}
\begin{theorem}\label{thm:main}
For every extension \(F/k\) and every \(m\ge0\)
the following are equivalent.
\begin{enumerate}
 \item \(D_m(\g_F)\) admits a canonical presentation.
 \item \(S_m(\g_F)\) admits a canonical presentation.
 \item Every simple factor of \([\g,\g]\) has type \(A\).
\end{enumerate}
Every such presentation has \((\dim\g-\ell)/2+m\) pairs.
Under \textup{(iii)} both centres are purely transcendental over
\(F\) of transcendence degree \(\ell\).
\end{theorem}

Taking \(F=E(t_1,\ldots,t_c)\) for \(E/k\) allows \(c\) additional
independent central variables. Under \textup{(iii)} both centres
then have transcendence degree \(\ell+c\) over \(E\).

Gelfand and Kirillov \cite[\S6]{GK} constructed Weyl generators in
type \(A\). For simple \(\g\), Premet \cite[Theorem~1.1]{Pr}
showed by reduction modulo primes that a Weyl presentation with
purely transcendental centre is possible only in types \(A,C,G_2\).
The Poisson question goes back to Vergne \cite[pp.~303--305]{V} and
is formulated in \cite[\S0.6]{GL}. 

Sections~\ref{sec:symbols} and~\ref{sec:obstruction} establish
a quadratic obstruction to both presentations.
Section~\ref{sec:negative} constructs it from a subdiagram of type
\(C_2\), \(G_2\) or \(D_4\) in any simple factor outside type \(A\).
In Section~\ref{sec:positive} we obtain the Poisson generators in
type \(A\) as leading symbols of the Gelfand--Kirillov generators
and extend the criterion to direct sums with solvable algebraic
Lie algebras.

\section{Canonical pairs and leading symbols}\label{sec:symbols}

Let \(A\) be either algebra in Theorem~\ref{thm:main} before passage
to fractions. Put
\[
 \HH=\Frac A,\qquad Z=\text{centre of }\HH,\qquad N=\dim\g+2m .
\]
We shall compare two ways of measuring degree in \(\HH\). The first
uses a basis of \(\g_F\) and the free pairs. The second, available
when we have a canonical presentation, counts only the momenta.
The comparison will tell us which elements of the first symbol field
must commute.

\subsection{Weights and fractions}\label{sec:weights}
Let \(a_1,\ldots,a_N\) be the generators given by a basis of
\(\g_F\) and the free pairs. Give \(a_i\) a positive integer weight
\(w_i\), scalars weight zero and products the sum of the weights.
Require every term of \(\bkt{a_i}{a_j}\) to have weight at most
\(w_i+w_j-2\).

Let \(A_d\) be the span of words of weight at most \(d\), with
\(A_d=0\) for \(d<0\). We have
\[
 A_i A_j\subseteq A_{i+j},\qquad
 \bkt{A_i}{A_j}\subseteq A_{i+j-2}.
\]
The Poincar\'e--Birkhoff--Witt theorem (PBW) and the ordered
monomial basis of the Weyl algebra give a basis
\(a^\alpha=a_1^{\alpha_1}\cdots a_N^{\alpha_N}\) of \(A\) and the corresponding basis for \(A_d\) consisting of \(a^\alpha\) with
\(\sum_i w_i\alpha_i\le d\). Retaining just
the component of each weight gives the associated graded algebra
\[
 \gr A=\bigoplus_{d\ge0} A_d/A_{d-1}
       =F[s_1,\ldots,s_N],\qquad s_i=a_i+A_{w_i-1}.
\]

For \(a\ne0\) write \(|a|\) for the least \(d\) with \(a\in A_d\)
and \(\sigma a\) for its class in \(A_d/A_{d-1}\), its
\emph{leading symbol}. Since \(\gr A\) is a domain,
\(\sigma a\,\sigma b\ne0\) for \(a,b\ne0\). Thus \(A\) is a domain,
\(|ab|=|a|+|b|\) and \(\sigma(ab)=\sigma a\,\sigma b\).

Applying Gelfand--Kirillov~\cite[\S1, Lemmas~1--2]{GK} with
products reversed gives the right Ore condition for \(A\).
Thus any nonzero \(b,d\in A\) have a common right multiple
\(bu=dv\ne0\), and every element of \(\HH\)
can be written as \(ab^{-1}\) with \(a,b\in A\), \(b\ne0\).

Put \(K=\Frac\gr A=F(s_1,\ldots,s_N)\). For \(a,b\ne0\) set
\[
 |ab^{-1}|=|a|-|b|,\qquad
 \sigma(ab^{-1})=\frac{\sigma a}{\sigma b}\in K,\qquad |0|=-\infty .
\]
Taking a common right denominator shows that these definitions
are independent of the fraction chosen. Weights still add and
symbols multiply. For \(i\in\mathbb Z\) and \(|x|\le i\), let
\(\sigma_i x=\sigma x\) if \(|x|=i\) and \(\sigma_i x=0\) otherwise.
For \(|x|,|y|\le i\), write \(x=ab^{-1}\), \(y=cb^{-1}\) with
a common right denominator. Then \(|x+y|\le i\) and
\[
 \sigma_i(x+y)=\frac{\sigma_{i+|b|}(a+c)}{\sigma b}
              =\sigma_i x+\sigma_i y .
\]

Taking the component of weight \(i+j-2\) in \(\bkt{A_i}{A_j}\)
defines a Poisson bracket on \(\gr A\). The product
rule and Jacobi identity pass to it by taking the indicated components
in the corresponding identities in \(A\). On extending the bracket
to \(K\) by the quotient rule we have, for \(a,b\in\HH^\times\),
\begin{equation}\label{eq:symbol}
 |\bkt{a}{b}|\le |a|+|b|-2,\qquad
 \{\sigma a,\sigma b\}=\sigma_{|a|+|b|-2}\big(\bkt{a}{b}\big).
\end{equation}
To see this for \(x=ab^{-1}\) and \(0\ne c\in A\), bracket \(a=xb\)
with \(c\). Then
\[
 \bkt{x}{c}=\big(\bkt{a}{c}-x\bkt{b}{c}\big)b^{-1}.
\]
The terms in parentheses have weight at most \(|a|+|c|-2\).
At weight \(|x|+|c|-2\) the right side gives
\[
 \frac{\{\sigma a,\sigma c\}-(\sigma x)\{\sigma b,\sigma c\}}
      {\sigma b}
 =\left\{\frac{\sigma a}{\sigma b},\sigma c\right\}.
\]
This proves \eqref{eq:symbol} on \(\HH^\times\times(A\setminus\{0\})\).
Skew-symmetry allows the fraction in the second argument too when
the first lies in \(A\). Repeating the displayed calculation with
\(c\in\HH^\times\) proves the general case.

\subsection{Canonical monomials}\label{sec:monomials}
Suppose \(q,p\) satisfy \eqref{eq:pairs}. We do not yet assume
generation. For \(\alpha,\beta\in\mathbb N^r\) order the monomials as
\(q^\alpha p^\beta\), with all positions first. The derivations
\[
 \partial_{q_i}=\bkt{p_i}{-},\qquad
 \partial_{p_i}=\bkt{-q_i}{-}
\]
act on these monomials as ordinary partial derivatives. Indeed each
sends the indicated generator to \(1\) and all others to zero.
The derivations kill \(Z\) and commute by Jacobi, since the brackets
of their defining elements are scalars.

In a nontrivial relation over \(Z\), choose a nonzero term with
\(|\alpha|+|\beta|\) maximal, where \(|\alpha|=\sum_i\alpha_i\).
Applying the corresponding derivatives gives
\[
 0=\partial_q^\alpha\partial_p^\beta
      \sum_{\mu,\nu} c_{\mu\nu}q^\mu p^\nu
   =\alpha!\,\beta!\,c_{\alpha\beta},
 \qquad \alpha!=\prod_i\alpha_i! .
\]
This is impossible in characteristic zero. Thus the ordered
monomials are independent over \(Z\). For a canonical presentation,
taking fractions identifies \(\HH\) with the Weyl division ring
over \(Z\) or the rational Poisson field \(Z(q,p)\).

For any subfield \(C_0\subseteq Z\) we have
\begin{equation}\label{eq:full}
 q,p\text{ generate }\HH\text{ over }C_0
 \quad\Longrightarrow\quad C_0=Z .
\end{equation}
Indeed, the algebra of ordered polynomials over \(C_0\) has
polynomial associated graded algebra for total degree, so the same
right Ore argument applies. Under the generation hypothesis write
\(z\in Z\) as \(PQ^{-1}\), where
\[
 P=\sum_{\alpha,\beta}a_{\alpha\beta}q^\alpha p^\beta,\qquad
 Q=\sum_{\alpha,\beta}b_{\alpha\beta}q^\alpha p^\beta\ne0,
 \qquad a_{\alpha\beta},b_{\alpha\beta}\in C_0 .
\]
Comparing coefficients in \(zQ=P\) over \(Z\) gives
\(zb_{\alpha\beta}=a_{\alpha\beta}\). For any \(b_{\alpha\beta}\ne0\)
we obtain \(z=a_{\alpha\beta}/b_{\alpha\beta}\in C_0\).

\subsection{Central coefficients}\label{sec:center}
We construct \(\ell\) algebraically independent central elements.
Put \(\mathfrak l=[\g_F,\g_F]\). Since \(\mathfrak l\) is semisimple,
its Killing form
\[
 (X,Y)=\operatorname{tr}(\ad X\,\ad Y)
\]
is nondegenerate. It is symmetric and invariant, so
\(([X,Y],a)=(X,[Y,a])\). Identify \(X\in\mathfrak l\) with the
functional \(a\mapsto(X,a)\). In these coordinates \(\{a,-\}\)
differentiates polynomials at \(X\) in the direction \([X,a]\).
Indeed, on linear functions \(b\) we have
\[
 \{a,b\}(X)=(X,[a,b])=([X,a],b).
\]

Write \(d=\dim\mathfrak l\) and
\[
 \det(\lambda I-\ad X)
 =\lambda^d+\sum_{j=1}^d f_j(X)\lambda^{d-j}.
\]
Each \(f_j\) is homogeneous of degree \(j\). Modulo \(\varepsilon^2\),
\[
 \ad(X+\varepsilon[X,a])
 =(I-\varepsilon\ad a)(\ad X)(I+\varepsilon\ad a).
\]
The outer factors are inverses modulo \(\varepsilon^2\), so the
characteristic polynomial has zero first derivative. Hence
\(\{a,f_j\}=0\) for every \(a\in\mathfrak l\). The centre of
\(\g_F\) and the free pairs also commute with the \(f_j\).

Choose a Cartan subalgebra of \([\g,\g]\) over \(k\) and extend
scalars to obtain a Cartan subalgebra \(\h_0\) of \(\mathfrak l\).
For each simple root \(\beta\) take a nonzero root vector
\(e_\beta\). As \(h\) varies in \(\h_0\), we have
\[
 [h,e_\beta]=\beta(h)e_\beta,\qquad
 \beta(h)^d+\sum_{j=1}^d f_j(h)\beta(h)^{d-j}=0 .
\]
Thus each \(\beta(h)\) is algebraic over the field generated
over \(F\) by the restrictions \(f_j|_{\h_0}\). The simple roots
form a basis of \(\h_0^*\), so \(F(\h_0)\) is algebraic over this
field. The restricted coefficients therefore have transcendence
degree \(\dim\h_0\) over \(F\). Choose \(\dim\h_0\) algebraically
independent restrictions. The corresponding polynomials on
\(\mathfrak l\) are independent, since any relation would restrict
to \(\h_0\). A basis of \(\liez\) supplies \(\dim\liez\) further
independent linear generators in \(\Sym(\g_F)\), giving
\(\dim\h_0+\dim\liez=\ell\) in all.

For the enveloping algebra use symmetrization, defined by
\[
 \sym(a_1\cdots a_j)=\frac{1}{j!}\sum_{\rho\in S_j}
 a_{\rho(1)}\cdots a_{\rho(j)} .
\]
The commutator with \(a\) acts on each factor, so
\([a,\sym f]=\sym\{a,f\}\). The symmetrizations are therefore
central. For \(f\) homogeneous of degree \(j\), the degree-\(j\)
component of \(\sym f\) in the ordinary PBW filtration is \(f\).
In a polynomial relation among the symmetrizations, give each
variable the degree of its corresponding polynomial. Taking
the PBW component of greatest weight would give a nontrivial
relation among the original independent polynomials. Thus in both cases
\begin{equation}\label{eq:center}
 \trdeg_F Z\ge\ell .
\end{equation}

\subsection{Interchanging the filtrations}\label{sec:compare}
For \(f\in K\), we call the derivation \(H_f=\{f,-\}\) Hamiltonian.
Let \(\Pi=(\{s_i,s_j\})_{i,j=1}^N\) be the bracket matrix of
the generators \(s_1,\ldots,s_N\) of \(\gr A\). For lists of rational
functions \(a=(a_i)\) and \(b=(b_j)\), the chain rule gives
\begin{equation}\label{eq:chain}
 \big(\{a_i,b_j\}\big)=\bigg(\sum_{k,l}\frac{\partial a_i}{\partial s_k}
\{s_k,s_l\}
\frac{\partial b_j}{\partial s_l}\bigg)=J_a\Pi J_b^{\mathsf T},\qquad
 (J_a)_{ij}=\frac{\partial a_i}{\partial s_j}.
\end{equation}
All ranks here are over \(K\).

For a subset \(U\subseteq\HH\) write
\(\sigma U=\{\sigma a:a\in U,\ a\ne0\}\). We write \(F(\sigma U)\) for the subfield of \(K\)
generated by these symbols over \(F\).

\pdfbookmark[3]{Proposition 2. The two filtrations}{hamiltonians}
\begin{proposition}\label{prop:derivations}
Suppose \(\HH\) has a canonical presentation with \(r\) pairs.
Write \(Z(q)\) for the field generated by the positions over the
centre. Then
\begin{equation}\label{eq:dim}
 2r+\trdeg_F Z=N,\qquad \trdeg_{F(\sigma Z(q))}K=r,\qquad
 \rk\Pi\le 2r\le N-\ell .
\end{equation}
Choose a transcendence basis \(m_1,\ldots,m_{N-r}\) of
\(F(\sigma Z(q))/F\) from \(\sigma Z(q)\). If \(\rk\Pi\ge N-\ell\),
any two elements of \(K\) commuting with all the \(m_i\) commute
with each other.
\end{proposition}

\begin{proof}
\emph{The momentum filtration.}
The \(q_i\) commute and are algebraically independent over \(Z\)
by Section~\ref{sec:monomials}. Allow rational functions of them
as coefficients on the left and put
\[
 R=\bigoplus_{\beta\in\mathbb N^r} Z(q)\,p^\beta,\qquad
 R_d=\bigoplus_{|\beta|\le d} Z(q)\,p^\beta,\qquad R_{-1}=0 .
\]
The sum is direct by Section~\ref{sec:monomials}, after clearing
the denominators of the coefficients in \(Z(q)\). For \(c\in Z(q)\),
the product and quotient rules give
\(\bkt{p_i}{c}=\partial c/\partial q_i\in Z(q)\). Moving a coefficient
past a momentum therefore introduces only terms of lower momentum
degree. Thus \(R_iR_j\subseteq R_{i+j}\), and the leading symbol
\(\tau\) for this filtration satisfies
\[
 \gr R=Z(q)[\tau p_1,\ldots,\tau p_r],\qquad
 \tau c=c\quad(c\in Z(q)^\times).
\]
The symbols \(\tau p_1,\ldots,\tau p_r\) are algebraically independent
over \(Z(q)\) because the monomials of momentum degree \(d\) give
a basis of \(R_d/R_{d-1}\).

Every element of \(\HH\) is a right fraction of ordered polynomials
in \(q,p\) over \(Z\), hence a right fraction of elements of \(R\).
In particular, for nonzero \(b,d\in R\), write \(b^{-1}d=uv^{-1}\)
in this way. Then \(bu=dv\ne0\). Thus the common-denominator
calculation in Section~\ref{sec:weights} extends \(\tau\) to the
same fractions on which \(\sigma\) is defined. Writing
\(\tau p=(\tau p_1,\ldots,\tau p_r)\), we have
\[
 \begin{array}{ll}
 \sigma:\HH^\times\longrightarrow K^\times,& F(\sigma R)=K,\\
 \tau:\HH^\times\longrightarrow Z(q,\tau p)^\times,& F(\tau A)=Z(q,\tau p).
 \end{array}
\]
For the first equality, each \(a_i\) is a fraction from \(R\),
so \(s_i=\sigma a_i\) is a quotient of symbols from \(R\).
For the second, each \(c\in Z(q)^\times\) and each \(p_i\) is
a fraction from \(A\), so \(c=\tau c\) and \(\tau p_i\) are
quotients of symbols from \(A\).

For example, take just one free pair \(q,p\), with both weights
one, and use that same pair for the presentation. Then
\[
 \sigma(q^2+p)=(\sigma q)^2,\qquad \tau(q^2+p)=\tau p .
\]
In the first filtration \(q^2\) has degree two and \(p\) degree
one. In the second \(q^2\) belongs to the coefficient field
\(Z(q)\) and has degree zero, while \(p\) still has degree one.

\smallskip
\noindent\emph{The two counts.}
An algebraically independent family of symbols gives many linearly
independent products of their lifts. We count these products in
the other filtration.
\[
 \begin{array}{c|c|c|c|c}
 \text{Space used}&\text{Symbol}&\text{Left scalars}
      &\text{Independence over}&\text{Bound}\\ \hline
 A_d&\tau&F&F&\trdeg_F Z(q,\tau p)\le N\\
 R_d&\sigma&Z(q)&F(\sigma Z(q))&\trdeg_{F(\sigma Z(q))}K\le r
 \end{array}
\]
Take \(b_1,\ldots,b_h\) in \(A\) in the first row or in \(R\)
in the second. Suppose their symbols \(\omega b_i\), for
\(\omega=\tau\) or \(\sigma\) respectively, are algebraically
independent over the indicated field. Choose an
integer \(a\ge1\) such that all \(b_i\) lie in \(A_a\) in the
first row or in \(R_a\) in the second.

Suppose \(\sum_\nu c_\nu b_1^{\nu_1}\cdots b_h^{\nu_h}=0\) is
a nontrivial left relation with distinct exponent vectors.
Let \(I\) consist of the nonzero terms of greatest
\(\omega\)-degree, counting the degree of \(c_\nu\) as well.
Taking that component gives
\[
 0=\sum_{\nu\in I}(\omega c_\nu)
             (\omega b_1)^{\nu_1}\cdots(\omega b_h)^{\nu_h}.
\]
In the first row \(\tau c_\nu=c_\nu\in F\). In the second
\(c_\nu\in Z(q)\), so \(\sigma c_\nu\in F(\sigma Z(q))\).
All displayed coefficients are nonzero, contradicting algebraic
independence.

In the first row \(|b_i|\le a\), so for \(0\le\nu_i\le n\) we have
\[
 |b_1^{\nu_1}\cdots b_h^{\nu_h}|
 =\sum_{i=1}^h\nu_i|b_i|
 \le a(\nu_1+\cdots+\nu_h)\le ahn .
\]
Thus all \((n+1)^h\) products lie in \(A_{ahn}\). In the second
row the same calculation with momentum degree places them in
\(R_{ahn}\). By left linear independence,
\[
 (n+1)^h\le
 \begin{cases}
  \dim_F A_{ahn}\le(ahn+1)^N &(\omega=\tau),\\
  \dim_{Z(q)} R_{ahn}\le(ahn+1)^r &(\omega=\sigma).
 \end{cases}
\]
Indeed each exponent of an ordered basis monomial is at most \(ahn\),
since the weights are positive. Comparing degrees in \(n\) gives
\(h\le N\) and \(h\le r\), respectively. Since
\(F(\tau A)=Z(q,\tau p)\) and \(F(\sigma R)=K\), the sets
\(\tau A\) and \(\sigma R\) contain transcendence bases of
\(Z(q,\tau p)/F\) and \(K/F(\sigma Z(q))\), respectively.

If \(\sigma c_1,\ldots,\sigma c_h\in\sigma Z(q)\) are algebraically
independent over \(F\), a polynomial relation among the \(c_i\)
would give a relation among their symbols by taking the terms
of greatest weight as above. Thus
\(\trdeg_F F(\sigma Z(q))\le\trdeg_F Z(q)\).
Since the \(q_i\) are algebraically independent over \(Z\) and
the \(\tau p_i\) over \(Z(q)\), additivity of transcendence degrees
gives
\[
 \begin{aligned}
 N&=\trdeg_F F(\sigma Z(q))+\trdeg_{F(\sigma Z(q))}K\\
  &\le\trdeg_F Z(q)+r\\
  &=\trdeg_F Z+2r\\
  &=\trdeg_F Z(q,\tau p)\le N .
 \end{aligned}
\]
Equality holds throughout. In particular
\(\trdeg_{F(\sigma Z(q))}K=r\), and \eqref{eq:center} gives
\(2r\le N-\ell\).

For the ordinary PBW filtration, Joseph~\cite[\S5.3, Proposition~(iii)]{J}
proved the equality of transcendence degrees before and after passage
to symbols for \(\ad\g\)-stable maximal commutative subfields of
\(D(\g)\). Here the comparison of the two filtrations gives this
equality for \(Z(q)\) without any stability assumption.

\smallskip
\noindent\emph{The rank bound.}
Since \(\sigma Z(q)\) generates \(F(\sigma Z(q))\) over \(F\),
we may choose a transcendence basis
\[
 m_i=\sigma c_i,\qquad c_i\in Z(q)^\times,\qquad 1\le i\le N-r .
\]
By \eqref{eq:symbol}, \(\{m_i,m_j\}=0\) since \(\bkt{c_i}{c_j}=0\).
Adjoin a transcendence basis \(t_1,\ldots,t_r\) of \(K\) over
\(F(\sigma Z(q))\). Together they form a transcendence basis
\[
 u=(m_1,\ldots,m_{N-r},t_1,\ldots,t_r)
\]
of \(K/F\). Write \(\nabla f=(\partial f/\partial s_j)_{j=1}^N\)
as a column. By the Jacobian criterion in characteristic zero,
rational functions in \(K=F(s_1,\ldots,s_N)\) are algebraically
independent over \(F\) if and only if their gradients are linearly
independent over \(K\). Thus the \(N\) rows
\((\nabla u_i)^{\mathsf T}\) of \(J_u\) are linearly independent,
so \(J_u\) is invertible.

With the \(m_i\) first, the chain rule \eqref{eq:chain} gives
\[
 J_u\Pi J_u^{\mathsf T}
 =\big(\{u_i,u_j\}\big)_{i,j=1}^N
 =\begin{pmatrix}
    0 & B\\
    -B^{\mathsf T} & D
   \end{pmatrix},
 \qquad B=(\{m_i,t_j\}),\quad D=(\{t_i,t_j\}).
\]
The first \(N-r\) rows have rank \(\rk B\), and the remaining
\(r\) rows increase the rank by at most \(r\). Since \(B\) has
\(r\) columns,
\[
 \rk\Pi=\rk(J_u\Pi J_u^{\mathsf T})
 \le\rk B+r\le 2r\le N-\ell .
\]

If \(\rk\Pi\ge N-\ell\), equality holds throughout, so the columns
of \(B\) are independent. Suppose \(\{m_i,a\}=\{m_i,b\}=0\) for
every \(i\). Since \(J_u\) is invertible, we can write
\(\nabla a=J_u^{\mathsf T}\left(\begin{smallmatrix}v\\w\end{smallmatrix}\right)\)
with \(v\in K^{N-r}\), \(w\in K^r\). Then
\[
 \begin{pmatrix}(\{m_i,a\})_i\\(\{t_j,a\})_j\end{pmatrix}
 =J_u\Pi\nabla a
 =\begin{pmatrix}0&B\\-B^{\mathsf T}&D\end{pmatrix}
  \begin{pmatrix}v\\w\end{pmatrix}.
\]
The first block gives \(Bw=0\), hence \(w=0\). It follows that
\[
 \{a,b\}=(\nabla a)^{\mathsf T}\Pi\nabla b
 =(v^{\mathsf T},0)J_u\Pi\nabla b
 =\sum_{i=1}^{N-r}v_i\{m_i,b\}=0 .
\]
\end{proof}

\section{A quadratic obstruction}\label{sec:obstruction}

The obstruction comes from three elements \(x,y,z\) of the symbol
field \(K\) with brackets
\begin{equation}\label{eq:preview}
 \{x,y\}=z,\qquad \{y,z\}=-ux,\qquad \{z,x\}=-vy
 \qquad (u,v\in F^\times).
\end{equation}
These relations imply that \(\chi=z^2-ux^2-vy^2\) commutes with
\(x,y,z\). For the obstruction we require \(\chi\) to commute
with all of \(K\).

Recall that a quadratic form is
\emph{anisotropic} over a field if its only zero over that field
is the zero vector.

Malcolmson~\cite[Theorem~2]{Mal} compared leading terms in the
quadratic Casimir to rule out a Weyl presentation for the enveloping
field of a nonsplit three-dimensional simple Lie algebra. Here the
triple lies in the symbol field, and the highest joint derivative
plays the role of the leading Laurent coefficient.

\pdfbookmark[2]{Proposition 3. A quadratic obstruction}{quadratic}
\begin{proposition}\label{prop:quadratic}
Suppose \(\rk\Pi\ge N-\ell\). Let \(u,v\in F^\times\) be such that
\(Q(X,Y,T)=T^2-uX^2-vY^2\) is anisotropic over \(K\).
If \(K\) contains \(x,y\) with
\begin{equation}\label{eq:cycle}
 z=\{x,y\}\ne0,\qquad \chi=Q(x,y,z),\qquad \{\chi,K\}=0 ,
\end{equation}
then \(\HH\) admits no canonical presentation.
\end{proposition}

\begin{proof}
Suppose a canonical presentation exists. Use \(R_d\) and
\(m_i=\sigma c_i\) as in the proof of Proposition~\ref{prop:derivations}.

\smallskip
\noindent\emph{Two homogeneous identities.}
The other two brackets in \eqref{eq:preview} follow from centrality.
Indeed,
\[
 \begin{aligned}
 0=\{y,\chi\}&=2z\{y,z\}-2ux\{y,x\}=2z(\{y,z\}+ux),\\
 0=\{x,\chi\}&=2z\{x,z\}-2vy\{x,y\}=2z(\{x,z\}-vy).
 \end{aligned}
\]
Dividing by \(2z\) gives \(\{y,z\}=-ux\) and \(\{z,x\}=-vy\).
For \(U=(X,Y,T)\in K^3\) put
\[
 J(U)=X\{Y,T\}+Y\{T,X\}+T\{X,Y\}.
\]
It follows that \(J(x,y,z)=-ux^2-vy^2+z^2=\chi\).
For \(b\in K\) the product rule gives
\[
 (bx)\{by,bz\}=b^3x\{y,z\}
                 +b^2xy\{b,z\}-b^2xz\{b,y\}.
\]
In the cyclic sum the two extra terms cancel against their
counterparts from the other two products. Thus for \(U=b(x,y,z)\)
we have
\begin{equation}\label{eq:system}
 Q(U)=\chi b^2,\qquad J(U)=\chi b^3 .
\end{equation}
Since \(z\ne0\) in \eqref{eq:cycle}, anisotropy gives \(\chi\ne0\).

\smallskip
\noindent\emph{Clearing denominators.}
Put \(D_i=H_{m_i}=\{m_i,-\}\). By Jacobi,
\([D_i,D_j]=H_{\{m_i,m_j\}}=0\). We claim that each \(D_i\)
is locally nilpotent on \(F[\sigma R]\), the subalgebra of \(K\)
generated by the symbols of elements of \(R\). Indeed,
\[
 \bkt{c_i}{Z(q)}=0,\qquad
 \bkt{c_i}{p_j}=-\frac{\partial c_i}{\partial q_j}\in Z(q),
 \qquad \bkt{c_i}{R_d}\subseteq R_{d-1}.
\]
For the last inclusion, bracketing an ordered product with \(c_i\)
replaces one momentum by a coefficient in \(Z(q)\). Moving this
coefficient to the left cannot increase momentum degree.
For \(0\ne a\in R_d\), \eqref{eq:symbol} gives
\[
 D_i(\sigma a)=0\quad\text{or}\quad
 D_i(\sigma a)=\sigma\big(\bkt{c_i}{a}\big)\in\sigma R_{d-1}.
\]
Thus \(D_i^{d+1}(\sigma a)=0\). By the product rule some power
of \(D_i\) kills each polynomial in these symbols.

Since \(F(\sigma R)=K\), choose a common nonzero denominator
\(b\in F[\sigma R]\) for \(x,y,z\). Then
\((b,U)=(b,bx,by,bz)\) is a nonzero solution of \eqref{eq:system}
in \(F[\sigma R]^4\).

\smallskip
\noindent\emph{The highest joint derivative.}
For \(\mu\in\mathbb N^{N-r}\) put
\[
 D^\mu=D_1^{\mu_1}\cdots D_{N-r}^{\mu_{N-r}},\qquad
 \mu!=\prod_i\mu_i!,\qquad D^{(\mu)}=\frac{D^\mu}{\mu!}.
\]
For each \(i\) some power \(D_i^{n_i}\) kills all four entries
of \((b,U)\). Since the \(D_i\) commute, \(D^\mu(b,U)=0\)
as soon as any \(\mu_i\ge n_i\). Choose the lexicographically
largest \(\nu\) with \(D^\nu(b,U)\ne0\), comparing indices at
the first coordinate where they differ.

For each entry \(a\) of \((b,U)=(b,X,Y,T)\) put \(a^*=D^{(\nu)}a\)
and write \(U^*=(X^*,Y^*,T^*)\). The choice of \(\nu\) guarantees
only that \((b^*,U^*)\ne(0,0)\).
For the \(i\)-th unit vector \(\varepsilon_i\), maximality gives
\(D_i a^*=\tfrac{1}{\nu!}D^{\nu+\varepsilon_i}a=0\).
Thus the entries of \(U^*\) commute by
Proposition~\ref{prop:derivations}, so \(J(U^*)=0\).

Each \(D_i\) obeys the product rule for multiplication and,
by Jacobi, for the Poisson bracket. Iterating and dividing by
the multi-index factorial gives
\[
 \begin{aligned}
 D^{(2\nu)}(X^2)
 &=\sum_{\lambda+\mu=2\nu}(D^{(\lambda)}X)(D^{(\mu)}X)
   =(X^*)^2,\\
 D^{(3\nu)}\big(X\{Y,T\}\big)
 &=\sum_{\lambda+\mu+\kappa=3\nu}
 (D^{(\lambda)}X)\{D^{(\mu)}Y,D^{(\kappa)}T\}
 =X^*\{Y^*,T^*\}.
 \end{aligned}
\]
In a nonzero term every index is at most \(\nu\). Since addition
preserves lexicographic order, a single strict inequality would
make the sum smaller than \(2\nu\) or \(3\nu\), respectively.
Thus only the term with all indices equal to \(\nu\) can survive.

The same calculation applies to \(b^2,b^3\). Since
\(D_i\chi=D_i u=D_i v=0\) for all \(i\), the two equations
in \eqref{eq:system} give
\[
 Q(U^*)=D^{(2\nu)}Q(U)=\chi(b^*)^2,\qquad
 J(U^*)=D^{(3\nu)}J(U)=\chi(b^*)^3 .
\]
If \(U^*=0\), the first identity gives \(\chi(b^*)^2=0\), hence
\(b^*=0\) since \(\chi\ne0\). This contradicts \((b^*,U^*)\ne(0,0)\).
Thus \(U^*\ne0\). But \(J(U^*)=0\) forces \(b^*=0\) by the second
identity, so \(Q(U^*)=0\), contradicting anisotropy.
\end{proof}

\subsection*{Extension of scalars and choice of parameters}\label{sec:parameters}
Take \(u,v\) algebraically independent over \(F\) and put \(E=F(u,v)\).
A canonical presentation persists under any extension of scalars.
Write \(\HH_F,\HH_E\) for the fraction algebras over
\(F,E\) and \(Z_F,Z_E\) for their respective centres. The ordered
monomials remain a basis after extending scalars from \(F\) to \(E\).
Thus every nonzero denominator stays nonzero, and the inclusion
before passage to fractions extends to \(\HH_F\hookrightarrow\HH_E\).

Write \(\langle\,\cdot\,\rangle\) for the division ring or field
generated by the indicated elements. Every numerator and denominator
over \(E\) is an \(E\)-linear combination of the same monomials,
so \(\HH_E=\langle E,\HH_F\rangle\).
Every element of \(Z_F\) commutes with both \(\HH_F\) and \(E\),
so \(Z_F\subseteq Z_E\).

If \(q,p\) give a canonical presentation over \(F\), they still
satisfy \eqref{eq:pairs} over \(E\), and
\[
 \HH_E=\langle E,\HH_F\rangle
      =\langle E,Z_F,q,p\rangle
      \subseteq\langle Z_E,q,p\rangle
      \subseteq\HH_E .
\]
Thus the same pairs generate \(\HH_E\) over its full centre.
It therefore suffices to exclude canonical presentations over \(E\).

To apply Proposition~\ref{prop:quadratic} over \(E\), we verify that
\(Q\) is anisotropic over the symbol field \(E(s_1,\ldots,s_N)\).
By PBW the symbols \(s_1,\ldots,s_N\) are algebraically independent
over \(E=F(u,v)\). Hence \(u,v\) are algebraically independent over
\(B=F(s_1,\ldots,s_N)\). In particular, \(u\) is not a square in
\(B(u)\). Clearing denominators in a zero of \(Q\) gives
\[
 T^2-uX^2=vY^2,\qquad X,Y,T\in B(u)[v].
\]
If \(T,X\) are not both zero, the left side has even degree in \(v\).
For equal degrees the leading coefficients cannot cancel, since
their quotient would give a square root of \(u\). The right side
is zero or has odd degree. Hence \(T=X=0\), and then \(Y=0\).

\section{The obstruction outside type \texorpdfstring{\(A\)}{A}}\label{sec:negative}

Suppose one simple ideal of \(\g\) has type other than \(A\).
We shall introduce the parameters \(u,v\) of \eqref{eq:preview}
into the brackets of a root \(\slie_2\) by two gradings of \(\g\).
We then choose a filtration and correct the three generators so
that their quadratic Casimir is central in the symbol field.

\subsection{Three subdiagrams and the commuting triples}\label{sec:triples}
Fix a Cartan subalgebra \(\h\) of \(\g\) over \(k\) and simple
roots \(\Delta\) in all components. Write
\[
 \g=\h\oplus\bigoplus_{\gamma\in\Phi}\g_\gamma,\qquad
 [a,w]=\gamma(a)w\quad(a\in\h,\ w\in\g_\gamma).
\]
For each positive root \(\gamma\) choose generators
\(e_\gamma,f_\gamma\) of the root spaces for \(\gamma,-\gamma\)
with
\[
 [e_\gamma,f_\gamma]=h_\gamma,\qquad
 [h_\gamma,e_\gamma]=2e_\gamma,\qquad
 [h_\gamma,f_\gamma]=-2f_\gamma .
\]
Here \(h_\gamma\) is the coroot. The corresponding reflection acts
on \(\h^*\) and \(\h\) by
\[
 s_\gamma(\eta)=\eta-\eta(h_\gamma)\gamma,\qquad
 s_\gamma(h)=h-\gamma(h)h_\gamma .
\]

In the chosen component take a multiple bond or the three bonds
at a trivalent vertex. Let \(\alpha\) be the short endpoint or
the trivalent vertex, respectively, and let \(B\) consist of the
other vertices of the subdiagram. We mark \(\alpha\) by \(\bullet\)
and the members of \(B\) by \(\circ\).
\begin{center}
\newcommand{\markedDiagram}[2]{\(\vcenter{\hbox{%
  \dynkin[ordering=Bourbaki,edge length=.82cm,root radius=.095cm]{#1}{#2}}}\)}
\begin{tabular}{@{}c@{\qquad\qquad}c@{\qquad\qquad}c@{}}
 \(B_n,C_n\ (n\ge2),\,F_4\) & \(G_2\) & \(D_n\ (n\ge4),\,E_6,E_7,E_8\) \\[5pt]
 \(C_2\)\quad\markedDiagram{C}{*o} &
 \(G_2\)\quad\markedDiagram{G}{*o} &
 \(D_4\)\quad\markedDiagram{D}{o*oo}
\end{tabular}
\end{center}
The involution in Section~\ref{sec:gradings} will negate each
of the chosen roots. To make it negate \(\alpha\) as well, we
seek pairwise orthogonal roots whose span contains \(\alpha\).
The roots in \(B\) are already pairwise orthogonal, with
\(\alpha(h_\beta)=-1\) for every \(\beta\in B\). Projecting
\(\alpha\) onto their common orthogonal complement gives
\[
 \alpha-\sum_{\beta\in B}\frac{\alpha(h_\beta)}{2}\,\beta
 =\alpha+\frac12\sum_{\beta\in B}\beta .
\]
Take \(\rho\) to be twice this projection and put
\[
 \rho=2\alpha+\sum_{\beta\in B}\beta,\qquad
 \Gamma=B\cup\{\rho\}.
\]
To verify that \(\rho\) is a root, observe that
\[
 \eta=\Bigl(\prod_{\beta\in B}s_\beta\Bigr)\alpha
     =\alpha+\sum_{\beta\in B}\beta
\]
is a root. In \(C_2\), \(B=\{\beta\}\) and \(\beta(h_\alpha)=-2\),
so \(\rho=s_\alpha(\beta)\). In \(G_2\) and \(D_4\) we have
\(\sum_{\beta\in B}\beta(h_\alpha)=-3\), from one triple bond
or three single bonds. Thus \(\eta(h_\alpha)=2-3=-1\) and
\(\rho=s_\alpha(\eta)\).

Of any two distinct roots in \(\Gamma\), one belongs to \(B\)
and has maximal length in the component. By orthogonality their
sum and difference are both longer, so neither is a root.
Consequently the triples \((e_\delta,h_\delta,f_\delta)\),
\(\delta\in\Gamma\), commute with one another.

For the marked root put
\[
 \s=k e_\alpha\oplus k h_\alpha\oplus k f_\alpha,\qquad
 \mathfrak a=\ker(\alpha|_{\h}),\qquad
 W=\bigoplus_{\gamma\in\Phi\setminus\{\pm\alpha\}}\g_\gamma .
\]
Since \(\alpha(h_\alpha)=2\), we have \(\h=\mathfrak a\oplus k h_\alpha\)
and hence
\begin{equation}\label{eq:split}
 \g=\mathfrak a\oplus\s\oplus W,\qquad
 \dim\mathfrak a=\ell-1,\quad \dim\s=3,\quad
 \dim W=\dim\g-\ell-2 .
\end{equation}
By definition \([\mathfrak a,\mathfrak a\oplus\s]=0\).
For any root \(\gamma\ne\pm\alpha\), neither \(\gamma+\alpha\)
nor \(\gamma-\alpha\) can be \(0\) or \(\pm\alpha\), since the
root system is reduced. Thus \([\mathfrak a\oplus\s,W]\subseteq W\).

\subsection{Rotation and the two parities}\label{sec:gradings}
For \(\gamma=\sum_{\beta\in\Delta}n_\beta\beta\) give \(\g_\gamma\)
the pair of integer degrees
\[
 \bigl(n_\alpha,\operatorname{ht}\gamma\bigr),\qquad
 \operatorname{ht}\gamma=\sum_{\beta\in\Delta}n_\beta ,
\]
and give \(\h\) degree \((0,0)\). These degrees add under brackets.
Each \(\delta\in\Gamma\) has even coefficient of \(\alpha\)
and odd height, since the roots in \(B\) are simple and
\(\operatorname{ht}\rho=2+|B|\in\{3,5\}\).

Define \(R\) on \(\g\) by
\[
 Rh=h\quad(h\in\h),\qquad
 Rw=(-1)^{\operatorname{ht}\gamma}w\quad(w\in\g_\gamma).
\]
Since heights add under brackets, \(R\) is a Lie automorphism
with \(R^2=1\). To obtain an involution interchanging \(\g_\alpha\)
and \(\g_{-\alpha}\), we rotate the commuting triples of
Section~\ref{sec:triples} by
\[
 \varphi=\prod_{\delta\in\Gamma}
 \left(\exp(\ad f_\delta)\exp(-\tfrac12\ad e_\delta)\right).
\]
The derivations in these exponentials strictly lower or raise
height, so they are nilpotent. For a nilpotent derivation \(D\),
\(\exp D=\sum_{j\ge0}D^j/j!\) is a finite sum with inverse
\(\exp(-D)\). By the iterated product rule,
\[
 (\exp D)[a,b]
 =\sum_{i,j\ge0}\frac{[D^i a,D^j b]}{i!\,j!}
 =[(\exp D)a,(\exp D)b].
\]
Thus \(\varphi\) is an automorphism. All factors except the one
indexed by \(\delta\) fix \(h_\delta\) and its triple, so
\[
 \varphi(h_\delta)
 =\exp(\ad f_\delta)(h_\delta+e_\delta)
 =h_\delta+e_\delta+(2f_\delta-h_\delta)-f_\delta
 =e_\delta+f_\delta .
\]

Put \(S=\varphi^{-1}R\varphi\). Then \(S^2=1\), and since
\(\delta\) and \(-\delta\) both have odd height for \(\delta\in\Gamma\),
\[
 S h_\delta=\varphi^{-1}R(e_\delta+f_\delta)
 =-\varphi^{-1}(e_\delta+f_\delta)=-h_\delta .
\]

From now on we read the degrees of \(a\) from \(\varphi(a)\).
Thus \(\varphi^{-1}\g_\gamma\) has degrees
\((n_\alpha,\operatorname{ht}\gamma)\) and \(\varphi^{-1}\h\)
has degrees \((0,0)\). They still add under brackets.
Reducing both degrees modulo two gives the two parities.
The first parity is unchanged, since bracketing with \(e_\delta\)
or \(f_\delta\) changes the first degree by an even integer.
If \(a\) has second parity \(j\), then
\(R\varphi(a)=(-1)^j\varphi(a)\), so \(Sa=(-1)^j a\).

For \(h\in\h\) put \(h_0=h-\tfrac12\sum_{\delta\in\Gamma}
\delta(h)h_\delta\). By orthogonality, for every \(\eta\in\Gamma\),
\[
 \eta(h_0)=\eta(h)-\tfrac12\eta(h)\eta(h_\eta)=0 .
\]
Thus \(h_0\) commutes with the triples indexed by \(\Gamma\),
so \(\varphi(h_0)=h_0\) and \(Sh_0=h_0\). Since \(Sh_\delta=-h_\delta\),
\[
 \begin{aligned}
 Sh&=Sh_0+\tfrac12\sum_{\delta\in\Gamma}\delta(h)Sh_\delta\\
   &=h_0-\tfrac12\sum_{\delta\in\Gamma}\delta(h)h_\delta
    =h-\sum_{\delta\in\Gamma}\delta(h)h_\delta .
 \end{aligned}
\]
For \(\eta\in\Gamma\), only the term with \(\delta=\eta\)
contributes by orthogonality, so
\[
 \eta(Sh)=\eta(h)-\sum_{\delta\in\Gamma}\delta(h)\eta(h_\delta)
         =\eta(h)-2\eta(h)=-\eta(h).
\]
Since \(2\alpha=\rho-\sum_{\beta\in B}\beta\) and
\(\Gamma=B\cup\{\rho\}\), we obtain
\[
 2\alpha(Sh)=\rho(Sh)-\sum_{\beta\in B}\beta(Sh)
            =-\rho(h)+\sum_{\beta\in B}\beta(h)=-2\alpha(h).
\]
Thus \(\alpha(Sh)=-\alpha(h)\).

For \(w\in\g_\gamma\) and \(h\in\h\), use \(S^2=1\) and \(Sh\in\h\)
to obtain
\[
 [h,Sw]=[S(Sh),Sw]=S[Sh,w]=S\bigl(\gamma(Sh)w\bigr)
       =\gamma(Sh)Sw .
\]
Thus \(S\) sends \(\g_\gamma\) into the root space for
\(h\mapsto\gamma(Sh)\). Applying this rule twice recovers
\(\gamma(h)\), so \(S\) permutes the root spaces.
For \(\gamma=\pm\alpha\) we have
\[
 [h,Sw]=\pm\alpha(Sh)Sw=\mp\alpha(h)Sw,\qquad
 S(\g_{\pm\alpha})=\g_{\mp\alpha}.
\]
Hence \(S\) permutes the remaining root spaces among themselves
and preserves their sum \(W\). Finally,
\[
 h\in\mathfrak a\ \Longleftrightarrow\ \alpha(h)=0
 \ \Longleftrightarrow\ \alpha(Sh)=0
 \ \Longleftrightarrow\ Sh\in\mathfrak a .
\]

Write \(Se_\alpha=c f_\alpha\), \(c\in k^\times\). Then
\(Sf_\alpha=c^{-1}e_\alpha\) and
\(Sh_\alpha=[c f_\alpha,c^{-1}e_\alpha]=-h_\alpha\).
Put
\[
 x=\tfrac12 h_\alpha,\qquad y=e_\alpha+c f_\alpha,\qquad
 z=e_\alpha-c f_\alpha .
\]
Thus \(Sx=-x,\ Sy=y,\ Sz=-z\). Since
\([x,e_\alpha]=e_\alpha\), \([x,f_\alpha]=-f_\alpha\) and
\([y,z]=-2c h_\alpha\), we obtain, with \(b=4c\),
\begin{equation}\label{eq:table}
 \begin{array}{c|ccc}
      &x&y&z\\ \hline
  \text{first parity}&0&1&1\\
  \text{second parity}&1&0&1
 \end{array}
 \qquad [x,y]=z,\quad [y,z]=-b x,\quad [z,x]=-y .
\end{equation}

A subspace is \emph{graded} if it contains the four parity
components of each of its elements. Let \(U\) be any summand
in \eqref{eq:split} and \(a\in U\). Grouping the terms of the
root space decomposition by first parity gives
\(a=a_0+a_1\), with \(a_0,a_1\in U\). Since \(S\) preserves
the first parity and acts by \((-1)^j\) on the second parity
component \(j\), we have
\[
 a_i=a_{i0}+a_{i1},\qquad Sa_i=a_{i0}-a_{i1}
 \quad(i=0,1).
\]
Since \(S(U)=U\), it follows that
\[
 a_{i0}=\frac{a_i+Sa_i}{2}\in U,\qquad
 a_{i1}=\frac{a_i-Sa_i}{2}\in U .
\]
Thus all three summands are graded.

\subsection{Rescaling the brackets}\label{sec:rescale}
Extend scalars to \(E=F(u,v)\). For the integer degrees of
Section~\ref{sec:gradings}, define an invertible linear map \(T\)
on each space of degree \((2n+i,2m+j)\) by
\[
 Ta=(u/b)^{-n}v^{-m}a,\qquad n,m\in\mathbb Z,\quad i,j\in\{0,1\}.
\]
For \(a,a'\) of parities \((i,j),(i',j')\), respectively, the
Lie bracket transported by \(T\) is given by
\begin{equation}\label{eq:carry}
 [a,a']_T:=T^{-1}[Ta,Ta']=(u/b)^{ii'}v^{jj'}[a,a'] .
\end{equation}
The first equality defines the new bracket. Since
\(T[a,a']_T=[Ta,Ta']\), the map \(T\) is an isomorphism from
the new Lie algebra to \(\g_E\). It extends to both fraction
algebras by fixing the free pairs.

To verify the second equality, first take \(a,a'\) of integer
degrees \((2n+i,2m+j)\) and \((2n'+i',2m'+j')\). Then
\[
 [Ta,Ta']=(u/b)^{-n-n'}v^{-m-m'}[a,a'].
\]
To apply \(T^{-1}\), recall that integer degrees add under
brackets. In the first coordinate we have
\[
 (2n+i)+(2n'+i')=2(n+n'+ii')+(i+i'-2ii').
\]
The remainder \(i+i'-2ii'\) is zero or one, so the quotient
upon division by two is \(n+n'+ii'\). In the second coordinate
it is \(m+m'+jj'\). Hence
\[
 \begin{aligned}
 T^{-1}[Ta,Ta']
 &= (u/b)^{-n-n'}v^{-m-m'}
    (u/b)^{n+n'+ii'}v^{m+m'+jj'}[a,a']\\
 &= (u/b)^{ii'}v^{jj'}[a,a'].
 \end{aligned}
\]
The factor depends only on the parities, so bilinearity gives
\eqref{eq:carry} for sums of homogeneous terms of the same parity.

Substituting the parities from \eqref{eq:table} gives
\[
 [x,y]_T=z,\qquad [y,z]_T=(u/b)(-b x)=-ux,\qquad
 [z,x]_T=v(-y)=-vy .
\]

For graded subspaces \(U,V\), \eqref{eq:carry} gives
\([U,V]_T=[U,V]\) as subspaces, since each homogeneous bracket
is multiplied by a nonzero scalar. Applying this to the graded
summands of \eqref{eq:split} gives
\[
 [\mathfrak a,\mathfrak a\oplus\s]_T=0,\qquad
 [\s,\s]_T=\s,\qquad [\mathfrak a\oplus\s,W]_T\subseteq W .
\]

\subsection{The bracket on the symbols}\label{sec:mixed}
Via the isomorphism \(T\) of Section~\ref{sec:rescale}, we identify
each generator \(a\) of the transported Lie algebra with \(Ta\)
in the original algebra. On \(Ta,Tb\), both the commutator in the
enveloping algebra and the Poisson bracket in the symmetric algebra
agree with the original Lie bracket. Thus by \eqref{eq:carry},
\[
 \bkt{a}{b}
 =T^{-1}\bigl(\bkt{Ta}{Tb}\bigr)
 =T^{-1}[Ta,Tb]_{\mathrm{old}}
 =[a,b]_T .
\]
From now on we write \([a,b]\) for \([a,b]_T\).
In both the Weyl and Poisson cases, \(\{\cdot,\cdot\}\) denotes
the Poisson bracket induced on the symbol field \(K\) by the
filtration of Section~\ref{sec:weights}.

To apply Proposition~\ref{prop:quadratic}, we want to isolate the
triple \(x,y,z\) in \(\s\) while keeping the Poisson rank at least
\(N-\ell\). We make \(\mathfrak a\) Poisson-central and retain
only the \(\mathfrak a\)-component of \([W,W]\). A single minor
will give both the rank bound and the invertibility needed in
Section~\ref{sec:correction}.

In the filtration of Section~\ref{sec:weights}, the symbol bracket
retains only terms of weight equal to the sum of the input weights
minus two. Give the free pairs weight one and \(\s\) weight two
to keep their brackets unchanged.
Write \(w(W)\) and \(w(\mathfrak a)\) for the weights assigned to
bases of the remaining summands in \eqref{eq:split}. The condition
on \([W,W]\) becomes
\[
 w(\mathfrak a)=2w(W)-2>\max\{w(W),2\}.
\]
The smallest integer choice is \(w(W)=3,\ w(\mathfrak a)=4\).
Write \(\pr_{\mathfrak a}\) for projection along \(\s\oplus W\).
By Section~\ref{sec:rescale}, \(\mathfrak a\) commutes with
\(\mathfrak a\oplus\s\). The remaining brackets are as follows.
\[
 \begin{array}{c|c|c|c}
 \text{Inputs}&\text{Bracket lies in}&
 \text{Weight retained}&\text{Symbol bracket}\\ \hline
 p'_i,q'_j & E & 1+1-2=0 & \delta_{ij}\\
 a,b\in\s & \s & 2+2-2=2 & [a,b]\\
 a\in\s,\ w\in W & W & 2+3-2=3 & [a,w]\\
 w,w'\in W &\mathfrak a\oplus\s\oplus W & 3+3-2=4
       & \pr_{\mathfrak a}[w,w']\\
 a\in\mathfrak a,\ w\in W & W & 4+3-2=5 & 0
 \end{array}
\]
In the last row the output weight is at most \(3<5\). Thus
\(\{\mathfrak a,K\}=0\) in the symbol field \(K=E(s_1,\ldots,s_N)\).

Choose a basis of \(\mathfrak a\) over \(k\). For \(W\) take the
basis \(w_1,\ldots,w_h\) consisting of the pairs
\(e_\gamma,f_\gamma\) for all positive roots \(\gamma\ne\alpha\)
in all components, as in \eqref{eq:split}.
Together with \(x,y,z\) these give a basis of \(\g\), which we
extend to \(E\). We use the same letters for the basis vectors and
their symbols. In particular \(E(\mathfrak a)\) is the rational
function field in the symbols of the chosen basis of \(\mathfrak a\).

Put
\[
 \Omega=(\{w_i,w_j\})_{i,j=1}^h
       =\big(\pr_{\mathfrak a}[w_i,w_j]\big)_{i,j=1}^h .
\]
Delete from \(\Pi\) the rows and columns for \(\mathfrak a\) and
\(z\). In the order \(w_1,\ldots,w_h,p'_1,q'_1,\ldots,p'_m,q'_m,x,y\),
the resulting principal submatrix is
\[
 \Pi_0=
 \begin{pmatrix}
  \Omega & 0 & M\\
  0 & J_m & 0\\
  -M^{\mathsf T} & 0 & zJ_1
 \end{pmatrix},
 \qquad
 J_1=\begin{pmatrix}0&1\\-1&0\end{pmatrix}.
\]
The free pairs commute with \(\g_E\) and give the block \(J_m\)
with \(m\) copies of \(J_1\) along the diagonal. The last block
is \(zJ_1\) since \(\{x,y\}=z\). Row \(i\) of \(M\) is
\((\{w_i,x\},\{w_i,y\})\), linear in the \(w_j\) by the table above.

The entries of \(\Pi_0\) are polynomial in \(u,v\) and the symbols.
Indeed, decompose the chosen basis vectors into parity components
over \(k\). By \eqref{eq:carry} each bracket of two components is
the original bracket multiplied by \((u/b)^{ii'}v^{jj'}\), where
\(i,i',j,j'\in\{0,1\}\) and \(b\in k^\times\) is the scalar
in \eqref{eq:table}. On the polynomial ring in \(u,v\) and the
symbols let \(\operatorname{ev}\) be the substitution
\[
 u=b,\qquad v=1,\qquad w_1=\cdots=w_h=0,\qquad z=1 ,
\]
with all other variables left indeterminate. Since
\(\operatorname{ev}(M)=0\) and \(\operatorname{ev}(z)=1\),
\[
 \operatorname{ev}(\Pi_0)
 =\operatorname{diag}\bigl(\operatorname{ev}(\Omega),J_{m+1}\bigr).
\]

At \(u=b,\ v=1\) every factor in \eqref{eq:carry} equals one,
so before projection we recover the original Lie bracket.
For \(\gamma+\eta\ne0\) we have
\([\g_\gamma,\g_\eta]_{\mathrm{old}}\subseteq\g_{\gamma+\eta}\),
where the right side is zero if \(\gamma+\eta\) is not a root.
Since \(\pr_{\mathfrak a}\) kills all root spaces, only the
pairs \(e_\gamma,f_\gamma\) contribute to \(\operatorname{ev}(\Omega)\).

The reflection \(s_\alpha\) fixes \(\mathfrak a\) pointwise and
sends \(h_\alpha\) to \(-h_\alpha\). Hence on
\(\h=\mathfrak a\oplus k h_\alpha\) the projection is
\((1+s_\alpha)/2\). Since reflections carry coroots to the
coroots of the reflected roots,
\[
 \operatorname{ev}\big(\{e_\gamma,f_\gamma\}\big)
 =\pr_{\mathfrak a}h_\gamma
 =\tfrac12\big(h_\gamma+h_{s_\alpha(\gamma)}\big).
\]
Since the simple reflection \(s_\alpha\) permutes the positive
roots other than \(\alpha\), both coroots are positive and hence
\(\pr_{\mathfrak a}h_\gamma\ne0\). Each \(\pr_{\mathfrak a}h_\gamma\)
is therefore a nonzero linear polynomial in the symbols of the
chosen basis of \(\mathfrak a\).

Thus \(\operatorname{ev}(\Omega)\) is block diagonal with blocks
\((\pr_{\mathfrak a}h_\gamma)J_1\). Since \(\det J_1=1\), we obtain
\[
 \operatorname{ev}(\det\Pi_0)=\operatorname{ev}(\det\Omega)
 =\prod_{\substack{\gamma>0\\\gamma\ne\alpha}}
     \big(\pr_{\mathfrak a}h_\gamma\big)^2\ne0 .
\]
It follows that \(\Omega\) is invertible over \(E(\mathfrak a)\)
and \(\det\Pi_0\ne0\) in \(K\). By \eqref{eq:split},
\begin{equation}\label{eq:minor}
 \rk\Pi\ge h+2m+2=\dim\g-\ell+2m=N-\ell .
\end{equation}

\subsection{Removing the mixed brackets}\label{sec:correction}
The symbols \(x,y,z\) have the required brackets with each other,
but may have nonzero brackets with \(W\). For each \(a\in\s\)
we seek a polynomial \(P\) in the \(w_i\) over \(E(\mathfrak a)\)
such that \(a-P\) commutes with \(W\). Writing
\(\partial_i f:=\{f,w_i\}\), we need to solve
\(\partial_i P=\partial_i a\) for \(1\le i\le h\).

To make the \(\partial_i\) ordinary partial derivatives, we want
coordinates \(t_j\) with \(\partial_i t_j=\delta_{ji}\).
Since \(\partial_i w_j=\Omega_{ji}\), regard \(w\) as a column
and put \(t=\Omega^{-1}w\). The entries of \(\Omega\) are central,
so
\[
 \partial_i t_j
 =\sum_k(\Omega^{-1})_{jk}\partial_i w_k
 =\sum_k(\Omega^{-1})_{jk}\Omega_{ki}=\delta_{ji}.
\]
Thus \(\partial_i=\partial/\partial t_i\) on
\(E(\mathfrak a)[t_1,\ldots,t_h]\). Jacobi gives
\([\partial_i,\partial_j]f=\{f,\{w_j,w_i\}\}=0\) for all \(f\in K\).

By the table in Section~\ref{sec:mixed}, \(\partial_i a\) is
linear in \(w\), hence linear in \(t\) since \(w=\Omega t\).
We therefore seek a homogeneous quadratic \(P\), that is, an
\(E(\mathfrak a)\)-linear combination of the products \(t_i t_j\).
For any such solution, Euler's identity gives
\(2P=\sum_i t_i\partial_i P=\sum_i t_i\partial_i a\). Set
\begin{equation}\label{eq:correction}
 \mu_a:=\frac12\sum_i t_i\partial_i a,\qquad a':=a-\mu_a .
\end{equation}
Since the \(\partial_i\) commute and \(\partial_j a\) is linear,
\[
 2\partial_j\mu_a
 =\partial_j a+\sum_i t_i\partial_i(\partial_j a)=2\partial_j a .
\]
Thus \(\{a',w_j\}=\partial_j a-\partial_j\mu_a=0\) for every
\(j\), and \(\mu_a\) is the unique homogeneous quadratic \(P\)
for which \(a-P\) commutes with \(W\).

The map \(a\mapsto a'\) is linear by \eqref{eq:correction}.
We show that it also preserves brackets. For \(a,b\in\s\),
Jacobi gives \(\partial_i\{a',b'\}
=\{\partial_i a',b'\}+\{a',\partial_i b'\}=0\).
Since \(b'\) commutes with the \(w_i\) and with \(E(\mathfrak a)\),
it commutes with every polynomial in \(t\) over this field,
in particular with \(\mu_a\). Hence
\[
 \{a',b'\}=\{a-\mu_a,b'\}=\{a,b'\}=\{a,b\}-\{a,\mu_b\}.
\]
Now \(\{a,t\}=\Omega^{-1}\{a,w\}\) is linear in \(t\), so
\(\{a,t_i t_j\}=\{a,t_i\}t_j+t_i\{a,t_j\}\) is homogeneous of
degree two. The same holds for \(\{a,\mu_b\}\) since the
coefficients of \(\mu_b\) are central.

Apply uniqueness to \(c=\{a,b\}\in\s\). Since
\(c-\{a,\mu_b\}=\{a',b'\}\) commutes with \(W\), we have
\(\{a,\mu_b\}=\mu_c\). Hence
\[
 \{a',b'\}=\{a,b\}-\mu_{\{a,b\}}=(\{a,b\})' .
\]
Applying this identity to \(x,y,z\) and using linearity gives
\[
 \{x',y'\}=z',\qquad \{y',z'\}=-ux',\qquad \{z',x'\}=-vy'.
\]

\begin{proof}[Proof of necessity in Theorem~\ref{thm:main}]
Each of \(\mu_x,\mu_y,\mu_z\) lies in \(E(\mathfrak a,w)\).
Since \(z\) is an independent variable over this field,
\(z'=z-\mu_z\ne0\). Adding back the three quadratics recovers
\(x,y,z\), so \(x',y',z'\) together with the \(w_i\), the symbols
of \(\mathfrak a\) and the free pairs generate \(K\).

With \(Q\) as in Proposition~\ref{prop:quadratic}, put \(\chi=Q(x',y',z')\).
Since \(\tfrac12\nabla Q(x',y',z')=(-ux',-vy',z')^{\mathsf T}\), the chain rule gives
\[
 \frac12\begin{pmatrix}\{x',\chi\}\\ \{y',\chi\}\\ \{z',\chi\}\end{pmatrix}
 =\begin{pmatrix}0&z'&vy'\\ -z'&0&-ux'\\ -vy'&ux'&0
 \end{pmatrix}
 \begin{pmatrix}-ux'\\-vy'\\z'\end{pmatrix}=0 .
\]
The corrected triple commutes with all the remaining generators,
so \(\chi\) is Poisson-central. The rank bound is \eqref{eq:minor}.
As shown at the
\hyperref[sec:parameters]{end of Section~\ref*{sec:obstruction}},
\(Q\) is anisotropic over \(K\) and any presentation over \(F\)
persists over \(E\). Proposition~\ref{prop:quadratic} therefore
excludes both canonical presentations over \(E\) and hence over \(F\).
\end{proof}

\section{Sufficiency in type \texorpdfstring{\(A\)}{A} and direct sums}\label{sec:positive}

\begin{proof}[Proof of sufficiency in Theorem~\ref{thm:main}]
Suppose every simple summand has type \(A\).

\smallskip
\noindent\emph{The central coefficients and the Weyl pairs.}
In each summand \(\slie_n(F)\) use the nondegenerate invariant
form \((X,Y)=\operatorname{tr}(XY)\) to identify the algebra
with its dual. Write
\[
 \det(\lambda I-X)
 =\lambda^n+\sum_{j=2}^n f_j(X)\lambda^{n-j},
\]
since the coefficient of \(\lambda^{n-1}\) is
\(-\operatorname{tr}X=0\). As in
Section~\ref{sec:center}, the identity
\[
 X+\varepsilon[X,a]=(I-\varepsilon a)X(I+\varepsilon a)
 \pmod{\varepsilon^2}
\]
gives \(\{a,f_j\}=0\), hence \([a,\sym f_j]=0\).
On \(h=\operatorname{diag}(h_1,\ldots,h_n)\) with
\(h_n=-\sum_{i<n}h_i\), we have
\[
 \prod_{i=1}^n(\lambda-h_i)
 =\lambda^n+\sum_{j=2}^n f_j(h)\lambda^{n-j}.
\]
Thus each \(h_i\) is algebraic over \(F(f_2(h),\ldots,f_n(h))\), so
\[
 \trdeg_F F(f_2(h),\ldots,f_n(h))
 =\trdeg_F F(h_1,\ldots,h_{n-1})=n-1 .
\]
The \(n-1\) restrictions are therefore algebraically independent,
and so are \(f_2,\ldots,f_n\).

Let \(Z_1,\ldots,Z_\ell\) consist of the \(\sym f_j\) from
all summands and a basis of \(\liez\). The summands use disjoint
variables, so the corresponding polynomials are independent.
By the PBW argument of Section~\ref{sec:center}, so are the \(Z_j\).

Gelfand and Kirillov~\cite[\S6, pp.~14--15]{GK} construct
\(n(n-1)/2\) canonical pairs which, together with
\(\sym f_2,\ldots,\sym f_n\), generate \(D(\slie_n(k))\).
The same elements generate \(D(\slie_n(F))\) over \(F\) by
the scalar extension argument at the
\hyperref[sec:parameters]{end of Section~\ref*{sec:obstruction}}.
Take these pairs in each summand and append the \(m\) free pairs.
The different families commute with one another. The resulting
pairs \(q,p\) therefore generate \(D_m(\g_F)\) over
\(F(Z_1,\ldots,Z_\ell)\), which is the full centre by \eqref{eq:full}.

\smallskip
\noindent\emph{Weights in the Gelfand--Kirillov construction.}
Use the filtration of Section~\ref{sec:weights} with weight two
on \(\g_F\) and weight one on the free generators. The symbol
bracket retains the Lie brackets in weight \(2+2-2=2\) and the
free pair brackets in weight \(1+1-2=0\). Thus the symbol field
is \(S_m(\g_F)\). To preserve the canonical relations on passing
to symbols, it suffices by \eqref{eq:symbol} to check that
\[
 |q_i|+|p_i|=2\qquad\text{for every }i .
\]

Fix a summand \(\slie_n(F)\). The recursion in
\cite[\S6, proof of Lemma~7]{GK} runs through \(a=n-1,n-2,\ldots,1\).
At stage \(a\) we write \((e_{ij})\) for the current \(a\times(a+1)\)
array in \(D(\slie_n(F))\). Its last column and diagonal give
the \(a\) canonical pairs at this stage,
\[
 Q_i=e_{i,a+1},\qquad P_i=e_{ii}Q_i^{-1}\qquad(1\le i\le a).
\]
At every stage the entries satisfy the matrix-unit relations.
In particular,
\[
 [e_{ij},Q_j]=[e_{ij},e_{j,a+1}]=Q_i\qquad(1\le i,j\le a).
\]

We prove by descending induction on \(a\) that
\[
 |e_{ij}|\le2\qquad(1\le i\le a,\ 1\le j\le a+1).
\]
For \(a=n-1\) the entries are
\(e_{ij}=E_{ij}-(\delta_{ij}/n)I\), where \(E_{ij}\) are the
matrix units. Each is a nonzero element of \(\slie_n(F)\) and
therefore has weight two.

Assume the bound for the array with \(a\) rows. By \eqref{eq:symbol},
\[
 |Q_i|=|[e_{ij},Q_j]|\le |e_{ij}|+|Q_j|-2\le |Q_j|
 \qquad(1\le i,j\le a).
\]
For \(j=i\) the two ends coincide, so \(|e_{ii}|=2\).
Thus the \(a\) pairs extracted at this stage satisfy
\[
 |P_i|+|Q_i|=|e_{ii}|-|Q_i|+|Q_i|=2 .
\]

If \(a>1\), the recursion gives each entry \(e'_{kl}\) of the
next \((a-1)\times a\) array as an \(F\)-linear combination of
\(e_{ij}Q_i^{-1}Q_j\) for \(1\le i,j\le a\).
Interchanging \(i,j\) in the estimate above gives the reverse
inequality \(|Q_j|\le |Q_i|\), so \(|Q_i|=|Q_j|\). Hence
\[
 |e'_{kl}|\le\max_{1\le i,j\le a}
 \bigl(|e_{ij}|-|Q_i|+|Q_j|\bigr)
 =\max_{1\le i,j\le a}|e_{ij}|\le2 .
\]
This proves the induction step. The weight sum is therefore two
for all \((n-1)+(n-2)+\cdots+1=n(n-1)/2\) pairs in this summand. Each free pair has weights \(1,1\).

\smallskip
\noindent\emph{Generation by the symbols.}
Write \(\sigma q=(\sigma q_i)_{i=1}^r\) and
\(\sigma p=(\sigma p_i)_{i=1}^r\). By \eqref{eq:symbol},
\[
 \{\sigma p_i,\sigma q_i\}=\sigma_0([p_i,q_i])=1 ,
\]
and every zero bracket remains zero. Thus the pair symbols are
canonical. Each \(\sigma Z_j\) commutes with the symbols of the
original generators, hence with all of \(S_m(\g_F)\). For a
coefficient \(f_j\) of degree \(j\), the PBW calculation gives
\[
 |\sym f_j|=2j,\qquad \sigma(\sym f_j)=f_j .
\]
The basis elements of \(\liez\) have weight two and give their
own linear symbols. Hence \(\sigma Z_1,\ldots,\sigma Z_\ell\)
are algebraically independent over \(F\). By
Section~\ref{sec:monomials} the pair symbols are independent
over the Poisson centre, so all these symbols together are
algebraically independent over \(F\).

For each original generator \(a\) from \(\g_F\) or the free pairs,
write \(a=PQ^{-1}\) with \(P,Q\) ordered polynomials in \(q,p\)
over \(F(Z_1,\ldots,Z_\ell)\). Choose a common denominator
\(0\ne d\in F[Z_1,\ldots,Z_\ell]\) of their coefficients. Then
\[
 a=PQ^{-1}=(Pd)(Qd)^{-1},
\]
where \(Pd,Qd\) are ordered polynomials in \(Z_1,\ldots,Z_\ell,q,p\)
over \(F\). For any such nonzero polynomial \(L\), collect equal
monomials and let \(L_{\mathrm{top}}\) be the sum of those of greatest
weight. As in the two counts of Section~\ref{sec:compare},
algebraic independence prevents cancellation in that weight, so
\[
 \sigma\big(L(Z_1,\ldots,Z_\ell,q,p)\big)
 =L_{\mathrm{top}}(\sigma Z_1,\ldots,\sigma Z_\ell,\sigma q,\sigma p)\ne0 .
\]
Thus \(\sigma a=\sigma(Pd)/\sigma(Qd)\) belongs to the field
generated by these symbols. As \(a\) runs through the original
generators, the \(\sigma a\) generate \(S_m(\g_F)\). Hence
\[
 S_m(\g_F)=F(\sigma Z_1,\ldots,\sigma Z_\ell,\sigma q,\sigma p).
\]
By \eqref{eq:full} the Poisson centre is
\(F(\sigma Z_1,\ldots,\sigma Z_\ell)\). Both centres are therefore
purely transcendental of degree \(\ell\) over \(F\), and
\eqref{eq:dim} gives \(2r=\dim\g+2m-\ell\) for any canonical
presentation.
\end{proof}

\Needspace{10\baselineskip}
\pdfbookmark[2]{Corollary 4. Direct sums}{directsums}
\begin{corollary}\label{cor:sum}
Let \(\g\) be as in Theorem~\ref{thm:main}, let \(\fr\) be a
finite-dimensional Lie algebra over \(k\), and fix \(H=D\) or \(S\).
Suppose \(H(\fr)\) admits a canonical presentation.
For every extension \(F/k\) and every \(m\ge0\),
\(H_m((\g\oplus\fr)_F)\) admits one precisely when
every simple factor of \([\g,\g]\) has type \(A\).
\end{corollary}
\begin{proof}
Let \(q,p\) be the \(s\) pairs for \(H(\fr)\). The scalar extension
argument at the \hyperref[sec:parameters]{end of Section~\ref*{sec:obstruction}}
shows that they generate \(H(\fr_F)\) over its centre \(C\).
The ordered monomials in a basis of \(\fr_F\) belong to the full
PBW basis, so every nonzero denominator remains nonzero and the
inclusion extends to \(H(\fr_F)\hookrightarrow H_m((\g\oplus\fr)_F)\).
Since \([\g_F,\fr_F]=0\), the elements of \(H(\fr_F)\) commute
with \(\g_F\) and the \(m\) free pairs. Thus \(C\) is central in
\(H_m((\g\oplus\fr)_F)\). We claim that
\[
 H_{m+s}(\g_C)\ \simeq\ H_m((\g\oplus\fr)_F) .
\]
Before passage to fractions on the left, send the last \(s\)
free pairs to \(q,p\) and fix \(C\), \(\g_F\) and the first
\(m\) free pairs. These images satisfy the defining relations,
so this gives a homomorphism into the right-hand side.

To check injectivity, let \(b_\nu\) run through the ordered
monomials in a basis of \(\g_F\) and the first \(m\) free pairs.
Group a relation among the images of the ordered monomials as
\[
 \sum_\nu b_\nu a_\nu=0,\qquad
 a_\nu=\sum_{\alpha,\beta}c_{\nu\alpha\beta}q^\alpha p^\beta
 \in H(\fr_F),\qquad c_{\nu\alpha\beta}\in C .
\]
Choose a common right denominator \(d\ne0\) for the \(a_\nu\)
and expand each \(a_\nu d\) in ordered monomials \(r^\gamma\)
in a basis of \(\fr_F\). Then
\[
 0=\sum_\nu b_\nu(a_\nu d)
   =\sum_{\nu,\gamma}\lambda_{\nu\gamma}b_\nu r^\gamma,
 \qquad \lambda_{\nu\gamma}\in F .
\]
With the basis of \(\fr_F\) ordered last, the \(b_\nu r^\gamma\)
are distinct PBW monomials. Hence \(a_\nu d=0\), so \(a_\nu=0\)
for each \(\nu\). By Section~\ref{sec:monomials} the \(q^\alpha p^\beta\)
are independent over \(C\), so every \(c_{\nu\alpha\beta}=0\).
Thus the homomorphism is injective and extends to fractions.

Its image contains \(C,q,p\), hence \(H(\fr_F)\), as well as
\(\g_F\) and the \(m\) free pairs. These generate the right-hand
side, proving the isomorphism. Applying Theorem~\ref{thm:main}
to the left-hand side over \(C/k\) with \(m+s\) free pairs gives
the stated criterion.
\end{proof}

\Needspace{9\baselineskip}
\pdfbookmark[2]{Corollary 5. Solvable algebraic summands}{solvablesummands}
\begin{corollary}\label{cor:solvable}
Let \(\g\) be reductive and \(\fr\) a solvable algebraic Lie
algebra over \(k\). For every extension \(F/k\) and every
\(m\ge0\), the following are equivalent.
\begin{enumerate}
 \item \(D_m((\g\oplus\fr)_F)\) admits a canonical presentation.
 \item \(S_m((\g\oplus\fr)_F)\) admits a canonical presentation.
 \item Every simple factor of \([\g,\g]\) has type \(A\).
\end{enumerate}
\end{corollary}
\begin{proof}
Since \(k\) is algebraically closed, the results of
McConnell~\cite[\S2.2, Corollary~6.4(1)]{Mc} and
Tauvel--Yu~\cite[Corollary~11.8]{TY}, applied to the zero ideals,
give canonical presentations of \(D(\fr)\) and \(S(\fr)\),
respectively. Corollary~\ref{cor:sum} now applies to both.
\end{proof}

\smallskip
\noindent\emph{Remark.}
Let \(V\) be the adjoint \(\slie_2\)-module, regarded as an abelian
Lie algebra. Corollary~\ref{cor:solvable} gives both presentations
for \(\slie_2\oplus(V\oplus V)\). With the diagonal adjoint action,
\(\slie_2\ltimes(V\oplus V)\) admits no Weyl presentation.
This nine-dimensional algebra is one of the first counterexamples
to the Gelfand--Kirillov conjecture for algebraic Lie algebras
over \(k\), found in 1996 by Alev, Ooms and Van den Bergh~\cite{AOV}.

\subsection*{Acknowledgement}
ChatGPT and Codex assisted in developing, checking and writing these proofs.

\enlargethispage{4\baselineskip}

\end{document}